\documentclass[11pt,a4paper]{amsart}
\usepackage[T1]{fontenc}
\usepackage[utf8]{inputenc}
\usepackage{lmodern}
\usepackage{amsmath,amssymb,amsthm}
\usepackage[a4paper,margin=28mm]{geometry}
\usepackage{microtype}
\usepackage{graphicx,xcolor}
\usepackage[colorlinks=true,linkcolor=blue!45!black,
  citecolor=blue!45!black,urlcolor=blue!45!black]{hyperref}
\newtheorem{maintheorem}{Theorem}

\newtheorem{maincorollary}{Corollary}

\newtheorem{theorem}{Theorem}[section]
\newtheorem{proposition}[theorem]{Proposition}
\newtheorem{lemma}[theorem]{Lemma}
\theoremstyle{definition}
\newtheorem{definition}[theorem]{Definition}
\newtheorem{remark}[theorem]{Remark}

\DeclareMathOperator{\sg}{sg}
\newcommand{\xiCan}{\xi_{\mathrm{can}}}

\newcommand*{\companionlink}[1]{%
  \href{https://github.com/ericstenhede-cloud/math/tree/main/Manuscripts/From\%20the\%20bundle\%20of\%20cooriented\%20lines\%20to\%20unexpected\%20genus-one\%20open\%20books\%20on\%20Seifert\%20fibered\%20contact\%20manifolds}{#1}}

\title[Genus-one open books on Seifert fibered contact manifolds]{From the bundle of cooriented lines\\to unexpected genus-one open books\\on Seifert fibered contact manifolds}
\author{Eric Stenhede}
\address{University of Vienna}
\email{eric.stenhede@univie.ac.at}
\date{November 13, 2026}

\begin{document}
\begin{abstract}
Let $Y$ be a closed oriented Seifert fibered three-manifold with oriented
base of positive genus and at most one exceptional fiber. We show that
every positive cooriented contact structure on $Y$ with maximal twisting
number $-1$ relative to this fibration has support genus at most one.
Now consider an open book whose page has positive genus and one
boundary component. If its monodromy is a positive power of the
right-handed boundary twist, it follows that the contact structure
it supports has support genus one. Some of these contact
manifolds admit Stein fillings of arbitrarily large Euler characteristic.
We also obtain support genus one for Boothby--Wang contact structures on
circle bundles of negative Euler number over closed oriented surfaces of
positive genus. We accompany this paper with some renderings that can
be found \companionlink{here}.
\end{abstract}
\maketitle

\setcounter{tocdepth}{1}
\tableofcontents
\smallskip

\section{Introduction}\label{sec:introduction}

Thurston and Winkelnkemper showed how to construct a positive
cooriented contact structure from an open book on a closed oriented
three-manifold \cite{TW75}. Giroux showed that the open book
determines this contact structure up to isotopy and that every
positive cooriented contact structure arises in this way
\cite{Gir02}. Since many different open books can support the same contact structure
$\xi$, it is natural to ask how small the genus of their pages can be.

Etnyre asked for bounds on this minimum in his 2004 paper on
planar open books \cite{Etn04}. He proved that every overtwisted contact
structure is supported by a planar open book and used symplectic
fillings to give examples for which genus zero is impossible. He
also pointed out that genus one might still suffice for every contact
structure. Etnyre and Ozbagci later named the minimum the
\emph{support genus} of $\xi$, written $\sg(\xi)$, and gave an
example with support genus exactly one
\cite{EO08}. Ozsv\'ath, Stipsicz
and Szab\'o found further obstructions to planarity using Heegaard
Floer homology \cite{OSS05}, and Wendl used holomorphic curves to
describe the strong symplectic fillings of planar contact manifolds
\cite{Wen10}. Whether any contact structure has support genus
greater than one remains open.

Where might we find such an example? In a 2012 note, Massot
\cite{Mas12} considered the oriented circle bundle of
Euler number $-1$ over a closed oriented surface of genus $g\geq1$.
It carries a contact form $\alpha$ whose Reeb flow generates the
circle action. Massot observed that among all open books compatible
with $\alpha$, the least possible genus is $g$. This raises
the question of whether one can lower the genus by varying the
contact form while keeping its kernel fixed. Massot suggested that
even with this freedom the minimum might still be $g$, so that
$\sg(\ker\alpha)=g$.

Baldwin returned to the question in the Kirby problem list. He asks
whether support genus can exceed one and whether it can be arbitrarily
large \cite[Problem~3.45(a),(b)]{BKR26}. In Remark~(3) he suggests
two places to look. The first is to take connected sums of contact
manifolds of support genus one. Orbegozo Rodriguez and the author
ruled out this approach by showing that the support genus of a
contact connected sum is at most the larger of the support genera
of its summands \cite{ORS26}.

Baldwin's second suggestion is to look for large support genus among
the contact structures determined by the abstract open books
$(P_{g,1},\tau_\partial^n)$. Here $P_{g,1}$ is a compact oriented
surface of genus $g$ with one boundary component, and $\tau_\partial$
is a positive Dehn twist about a curve parallel to its boundary.
The idea is to take both the genus $g$ and the number $n$ of positive
twists to be large. When $n=1$, we recover the contact
structure considered by Massot.
In this paper we show that all these contact structures with
$g,n\geq1$, and many others, have support genus one. Our main
theorem constructs genus-one open books supporting a broader class
of contact structures on Seifert fibered three-manifolds.

\subsection{Main results}\label{sec:main-results}

Consider a Seifert fibration $p:Y\to\Sigma_g$ of a closed oriented
three-manifold over a closed oriented surface of genus $g$, and let
$\xi$ be a positive cooriented contact structure on $Y$. Choose a
regular fiber $K$. A nearby fiber gives $K$ its \emph{fiber framing}.

Suppose we isotope $K$ to a Legendrian knot $L$, that is, a knot
tangent to $\xi$. The \emph{contact framing} of $L$ is represented by a vector field
along $L$ that is tangent to $\xi$ and transverse to $L$. We measure the
twisting of this framing relative to the fiber framing transported
along the isotopy. The supremum of these integers, as both $L$ and
the isotopy vary, is the \emph{maximal twisting number} of $\xi$
relative to $p$, denoted by $t(\xi)$ \cite{Mas08}.

Our main result is the following.

\begin{maintheorem}\label{thm:main}
Let $p:Y\to\Sigma_g$ be a Seifert fibration of a closed oriented
three-manifold over a closed oriented surface of genus $g\geq1$.
Suppose that $p$ has at most one exceptional fiber.
If $\xi$ is a positive cooriented contact structure on $Y$ with
$t(\xi)=-1$ relative to $p$, then $\sg(\xi)\leq1$.
\end{maintheorem}

Our first application computes the support genus for the contact structures in Baldwin's suggestion.

\begin{maincorollary}\label{cor:boundary}
Let $P_{g,1}$ be a compact oriented surface of genus $g\geq1$
with one boundary component, and let $\tau_\partial$ be a positive
Dehn twist about a curve parallel to its boundary. For $n\geq0$, let
$(Y_{g,n},\xi_{g,n})$ be the contact manifold determined by the
abstract open book $(P_{g,1},\tau_\partial^n)$.
If $n\geq1$, then $\sg(\xi_{g,n})=1$.
\end{maincorollary}

For $n=0$ the monodromy is the identity and the contact structure
is planar (Remark~\ref{rem:identity-monodromy}). When $n=1$, we recover Massot's example on the circle bundle of
Euler number $-1$ over $\Sigma_g$. This example also generalizes
in another direction. We can keep the base $\Sigma_g$ fixed and
allow the circle bundle to have any negative Euler number. On each
such bundle, the construction of Boothby and Wang \cite{BW58} gives
a contact form whose Reeb flow is the circle action. Its kernel is
called the \emph{Boothby--Wang contact structure}.

\begin{maincorollary}\label{cor:bw}
Let $Y$ be the oriented circle bundle of Euler number $-d$ over a
closed oriented surface of genus $g$, where $g,d\geq1$. Its
Boothby--Wang contact structure has support genus one. It is supported
by an open book on $Y$ corresponding to the abstract open book
$(P_{g,d},\tau_{\delta_1}\cdots\tau_{\delta_d})$.
Here $P_{g,d}$ is a compact oriented surface of genus $g$ with
$d$ boundary components, and $\tau_{\delta_i}$ is a positive Dehn twist
about a curve $\delta_i$ parallel to the $i$th boundary component.
\end{maincorollary}

There is also a consequence for Stein fillings. A \emph{Stein filling}
of $(Y,\xi)$ is a compact Stein surface whose strictly pseudoconvex
boundary, with its induced contact structure, is contactomorphic
to $(Y,\xi)$. Baykur and Van Horn-Morris \cite{BV18}
observed that it was open whether the Euler characteristics of the
Stein fillings of a fixed contact manifold of support genus one are
bounded above. Corollary~\ref{cor:boundary} lets us answer this
question using fillings that are already known.

\begin{maincorollary}\label{cor:fillings}
Fix $g\geq3$ and $n=1$, or $g\geq2$ and $n\geq2$. Let
$(Y_{g,n},\xi_{g,n})$ be the contact manifold determined by the
abstract open book $(P_{g,1},\tau_\partial^n)$, where
$P_{g,1}$ has genus $g$ and one boundary component and
$\tau_\partial$ is a positive Dehn twist about a curve parallel to its boundary.
Then $\sg(\xi_{g,n})=1$, and $(Y_{g,n},\xi_{g,n})$ admits Stein
fillings of arbitrarily large Euler characteristic.
\end{maincorollary}

\begin{proof}
In these ranges, Baykur, Monden and Van Horn-Morris
\cite[Theorems~A and~B(2)]{BMV17} give arbitrarily long
factorizations of $\tau_\partial^n$ into positive Dehn twists about
nonseparating curves. See also the earlier constructions of Dalyan,
Korkmaz and Pamuk \cite{DKP15}. A factorization of length $\ell$
gives a Stein filling obtained by attaching $\ell$ two-handles to
$P_{g,1}\times D^2$ \cite[Section~1.3 and Theorem~5]{AO01},
so its Euler characteristic is
$1-2g+\ell$. Corollary~\ref{cor:boundary} gives $\sg(\xi_{g,n})=1$.
\end{proof}

\subsection{A guide to the paper and the proof of the main theorem}\label{sec:strategy}

Section~\ref{sec:preliminaries} collects the definitions and standard
results used throughout the paper. We recommend that readers with a
working knowledge of three-dimensional contact topology begin with
Section~\ref{sec:constructions} and consult the preliminaries as needed
for notation and conventions. Readers interested primarily in the
paper's original contribution can go directly to
Section~\ref{sec:main-proof} for the proof of Theorem~\ref{thm:main}.

Section~\ref{sec:constructions} recalls two constructions from the
literature in the form we need for the proof. We first
consider the bundle of cooriented lines $\pi:V\to\Sigma_g$ with its
canonical contact structure $\xiCan$. Adapting a construction of
Giroux \cite{Gir91}, Massot uses a Morse function on $\Sigma_g$ to
obtain a genus-one open book supporting $\xiCan$ \cite{Mas12}.
His construction also shows that a Legendrian fiber of $\pi$ lies in
the interior of one of the pages. The second construction starts
with any Legendrian knot in the interior of a
page of an open book supporting a given contact structure. Following
Ozbagci and Onaran \cite{Ozb06,Ona10}, we explain how to place the
components of a link obtained from that knot by successive Legendrian
push-offs and stabilizations on distinct pages of an open book
supporting the same contact structure, without increasing the
genus.

To prove Theorem~\ref{thm:main} in Section~\ref{sec:main-proof},
we begin by showing that $(Y,\xi)$ is either contactomorphic to
$(V,\xiCan)$ or obtained from it by nonzero rational contact surgery
on a Legendrian fiber. To see why, we put $\xi$ in Massot's normal form
by an isotopy \cite{Mas08}. Outside the preimage of a suitable disk
in $\Sigma_g$, the contact planes project to cooriented lines on the
base. Since $t(\xi)=-1$, going once around a fiber traces out each
such line at the base point exactly once. This identifies the
contact structure there with $\xiCan$ over the same part of the
base. In $V$, the preimage of the disk is a standard Legendrian
neighborhood of a fiber. In $Y$, it is a solid torus because there
is at most one exceptional fiber. To recover $(Y,\xi)$ we glue this solid torus, with its given tight
contact structure, to the exterior of the Legendrian fiber. If the
meridians agree, we recover $(V,\xiCan)$ itself. Otherwise this
gluing is the required contact surgery. The two constructions of Section~\ref{sec:constructions} now fit
together. We can choose the genus-one open book on $V$ so that the
fiber on which we do surgery lies on a page. Ding and Geiges
\cite{DG01,DG04} replace the prescribed surgery by contact
$\pm1$-surgeries on a link of the kind considered in
Section~\ref{sec:placement}, so we can put its components on
distinct pages while keeping the genus one. Each surgery then
changes the monodromy by a Dehn twist and leaves the topology of the page
unchanged. This gives a genus-one open book on $Y$ supporting $\xi$.

In Section~\ref{sec:applications} we prove
Corollaries~\ref{cor:boundary} and~\ref{cor:bw}.

\medskip
\noindent\textbf{Figures and animations.}
While writing this paper, I wanted to draw a genus-one open book
supporting the contact structure $\xi_{2,1}$ determined by the abstract
open book $(P_{2,1},\tau_\partial)$. The idea was to give the reader a
three-dimensional model of the ambient manifold, with a slider to move
through the pages and contact planes drawn at a few points so one could
see how the pages sit relative to them.

I started by drawing the base surface $\Sigma_2$ as an octagon with
opposite sides identified by translation. This gives a common way to
picture the two circle bundles that appear in the proof: the bundle
$V$ of cooriented lines of $\Sigma_2$ and the circle bundle $Y_{2,1}$.
The first step was to draw a Morse function on the octagon and use
Massot's construction to draw the resulting genus-one open book on
$V$. The plan was then to perform three trivial positive stabilizations
of this open book, place the components of the Legendrian surgery link
on distinct pages, and carry out the contact surgeries to reach
$(Y_{2,1},\xi_{2,1})$.

The Morse function and the open book on $V$ came out much as I had
hoped. In theory, the next step is clear. The proof tells us how to
positively stabilize the open book so that it still supports $\xiCan$
and the components of the surgery link lie on distinct pages.
The difficulty was in turning that construction into a precise plot.
I had already fixed a concrete model for $V$ and its contact planes,
and I wanted to draw the stabilized pages in those same coordinates,
so that one could see how the new open book sits in the same contact
manifold. I tried several ways of doing this, but none gave a picture
I found particularly clear or pleasing to look at.

So I decided to stop the illustrations in the paper at the open book
on $V$. Section~\ref{sec:genus-two-example} shows the Morse function
and one page of this open book, with the Legendrian fiber visible in
its interior.

The \companionlink{interactive animations accompanying this paper}
show the Morse function and the open book on $V$.
I plan to include some of the later attempts there as well. Some are
prettier than others, and I may revisit them over time.

\medskip
\noindent\textbf{AI statement and scope of the paper.}
This paper began with a single question I asked ChatGPT 6 Pro:
``Can you prove that the contact structures supported by
$(P_g,\tau_\partial)$ all have support genus equal to one?''
The argument it gave went further than I had asked. It first proved
Theorem~\ref{thm:main} and then deduced Corollary~\ref{cor:boundary}.
Corollary~\ref{cor:bw} follows by a similar argument, and
Corollary~\ref{cor:fillings} is a short observation combining
Corollary~\ref{cor:boundary} with known results on Stein fillings.

After getting the proof of Theorem~\ref{thm:main} in early September,
I kept working with AI to see whether I could prove that every positive
cooriented contact structure on a closed oriented Seifert fibered
three-manifold has support genus at most one. I didn't succeed, and
eventually I lost interest in pursuing the question. By then I had
accumulated hundreds of pages of AI-generated mathematics, much of it
going well beyond what appears here. I realized I was never going to
read through all of it carefully enough to turn it into a paper. So I
chose one proof that I found particularly beautiful, polished the
argument, and tried to present it as clearly as I could.

A final remark. The thing I found more satisfying was trying to create 3D animations for the objects appearing in this article. I think AI could be actually very helpful in this direction and in visualization of mathematical objects in general.

\medskip
\noindent\textbf{Acknowledgments.}
This research was funded by the Austrian Science Fund
(FWF) [\href{https://doi.org/10.55776/PAT7436924}{10.55776/PAT7436924}]. For open access purposes, the author has applied a CC BY public copyright license to any author accepted manuscript version arising from this submission.

I also thank OpenAI for providing access to ChatGPT through the
\emph{ChatGPT for Academic Researchers} program.

\section{Preliminaries and conventions}\label{sec:preliminaries}

All manifolds are smooth. The ambient three-manifolds and the base
surfaces are connected and oriented. We use Legendrian knots without
a chosen orientation.

\subsection{Contact structures and open books}
We consider only positive cooriented contact structures.
Thus, on a three-manifold $Y$, we write $\xi=\ker\alpha$,
where the \emph{contact form} $\alpha$ satisfies $\alpha\wedge d\alpha>0$
and specifies the coorientation. Its \emph{Reeb vector field} $R_\alpha$
is determined by $\alpha(R_\alpha)=1$ and $d\alpha(R_\alpha,\cdot)=0$.
Its flow preserves $\alpha$.
A \emph{contactomorphism} is a diffeomorphism preserving the contact
structures and their coorientations. Such a diffeomorphism
automatically preserves the orientations of the underlying
three-manifolds, since we only consider positive contact structures.
A \emph{contact isotopy} of $(Y,\xi)$ is a smooth family of
contactomorphisms $\phi_t:(Y,\xi)\to(Y,\xi)$, $t\in[0,1]$,
with $\phi_0=\mathrm{id}_Y$.
Contact structures are \emph{isotopic} if joined by a smooth family
of contact structures; on a closed manifold, Gray's stability
theorem \cite{Gra59} ensures that such a family is induced by
an ambient isotopy.

An \emph{open book} $\mathcal{O}=(B,\theta)$ on a closed oriented
three-manifold $Y$ consists of
a nonempty oriented link $B$, the \emph{binding}, and a fibration
$\theta:Y\setminus B\to S^1$. We also require that the closures of its fibers, called
\emph{pages}, are oriented Seifert surfaces for $B$.
The genus $g(\mathcal{O})$ of the open book is the genus of a page; an open book of
genus zero is called \emph{planar}.

An \emph{abstract open book} is a pair $(P,\varphi)$, where $P$
is a compact connected oriented surface with nonempty boundary and
$\varphi:P\to P$ is an orientation-preserving diffeomorphism equal
to the identity near $\partial P$, called the \emph{monodromy}.
We write $P_{h,r}$ for a page of genus $h$ with $r$ boundary components.
An open book determines such a pair by choosing a page and a return
map. Conversely, an abstract open book determines a three-manifold
with an open book, up to diffeomorphism; see \cite[Section~2]{Etn06}
for an extended introduction to these objects and the precise relation between these constructions.

Following Giroux \cite{Gir02}, an open book
\emph{supports} a contact structure $\xi$ if $\xi$ admits a
contact form $\alpha$ that is positive on the binding and
whose exterior derivative is positive on the interiors of
the pages. Such a form will be called
\emph{compatible} with the open book. Equivalently, a contact form
is compatible with an open book if its Reeb vector field is
positively tangent to the binding and positively transverse to
the interiors of the pages.

Given a page of an open book on $Y$, plumbing it with a positive
Hopf band along a properly embedded arc produces a page of a
new open book on the same manifold $Y$. Stallings proved this for
fibered links in $S^3$ \cite[Theorem~1]{Sta78}. Giroux states it for
open books on an arbitrary closed oriented three-manifold
\cite{Gir02}. The resulting open book is called a
\emph{positive stabilization} of the original open book.
In the abstract description, choose a properly embedded arc
in $P$ and attach a one-handle at its endpoints. Extend
$\varphi$ by the identity over the handle and compose it
with a positive Dehn twist about the curve formed by the
arc and the handle core \cite[Definition~2.19]{Etn06}.

\begin{theorem}[Giroux's correspondence
{\cite{Gir02}}]
\label{thm:giroux-correspondence}
Let $Y$ be a closed connected oriented three-manifold. Every open book on $Y$ supports
a unique positive cooriented contact structure up to isotopy, and every positive
cooriented contact structure on $Y$ is supported by an open book.
Two open books on $Y$ support isotopic contact structures if and
only if they are related by isotopies, positive stabilizations,
and positive destabilizations.
\end{theorem}

Thurston and Winkelnkemper \cite{TW75} showed that every open book on
a closed oriented three-manifold supports a positive contact structure.
Breen, Honda, and Huang \cite{BHH23} proved the Giroux correspondence
in arbitrary dimensions. For a three-dimensional proof of the
stabilization statement, see Licata, Scharitzer, and V\'ertesi
\cite{LSV26}.

\subsection{Legendrian knots, framings, and contact surgery}
\label{sec:framings}\label{sec:contact-surgery}
A knot $L$ in a contact three-manifold $(Y,\xi)$ is \emph{Legendrian}
if $T_xL\subset\xi_x$ at every $x\in L$.
A \emph{Legendrian isotopy} is a smooth isotopy $L_t$, $t\in[0,1]$,
through Legendrian knots. Every Legendrian isotopy is induced by
an ambient contact isotopy: there is a contact isotopy $\phi_t$
of $(Y,\xi)$ such that $\phi_t(L_0)=L_t$ for every $t\in[0,1]$;
see \cite[Theorem~2.6.2]{Gei08} for a proof.

The \emph{contact framing} of a Legendrian knot $L$ is represented by a vector field along
$L$ tangent to $\xi$ and transverse to $L$.
A \emph{standard Legendrian neighborhood} $N(L)$ is a neighborhood
contactomorphic to
\[
 \{u^2+z^2\leq\delta^2\}
 \subset\bigl(S^1\times\mathbb R^2,\ker(dz-u\,d\vartheta)\bigr),
 \qquad \delta>0,
\]
with $L$ corresponding to $\{u=z=0\}$. Every Legendrian knot admits
such a neighborhood \cite[Section~3]{DG01}.

A \emph{Legendrian push-off} of $L$ is any Legendrian knot represented in
such a model by $\{u=0,z=c\}$ for small $c\neq0$; equivalently, a Legendrian push-off can be obtained by moving $L$ along the flow
of a Reeb vector field for a sufficiently small nonzero time.
A \emph{Legendrian stabilization} replaces a short arc of $L$ by
one whose projection to the $(\vartheta,z)$-plane has an additional
zigzag with two cusps. Up to Legendrian isotopy, there are two local choices for this modification; see
\cite[Section~2.7 and Figure~19]{Etn05} for details.

If a knot lies on an oriented surface, its \emph{surface framing} is represented
by a vector field tangent to the surface and transverse to the knot;
for a page, this is called the \emph{page framing}.
The twisting of a Legendrian knot relative to a reference framing is
the integer measuring the rotation of its contact framing relative
to that framing. A contact structure is \emph{overtwisted} if it
contains an embedded disk with Legendrian boundary whose contact
framing agrees with its disk framing; otherwise it is \emph{tight}.

For a Legendrian knot in $(Y,\xi)$ lying in the interior of a page
of an open book supporting $\xi$, the page framing agrees with the
contact framing
\cite[Lemma~7]{Ozb06}.

We are now ready to define contact surgery.

\begin{definition}[Contact surgery {\cite[Section~3]{DG01}}]
\label{def:contact-surgery}
Let $L\subset(Y,\xi)$ be a Legendrian knot, and let $N(L)$ be a
standard Legendrian neighborhood. Write $(\mu,\lambda_L)$ for the
positive basis of $H_1(\partial N(L);\mathbb Z)$ given by the
meridian and contact longitude, defined up to simultaneous change of sign.
Here the contact longitude is represented by a Legendrian push-off
of $L$ lying on $\partial N(L)$.

Let $r=a/b\in\mathbb Q\setminus\{0\}$ be in lowest terms.
Choose a solid torus $W$ and an orientation-preserving diffeomorphism
$\varphi:\partial W\to\partial N(L)$ sending a meridian of $W$
to $a\mu+b\lambda_L$, where both boundary tori are oriented as
boundaries of their respective solid tori. Choose a collar $C_W$ of
$\partial W$ inside $W$ and a collar $C_L$ of $\partial N(L)$ inside
$N(L)$, and extend $\varphi$ to a diffeomorphism
$\widehat\varphi:C_W\to C_L$.

A \emph{contact $r$-surgery} on $L$ consists of choosing a tight
contact structure $\eta$ on $W$ satisfying
\[
 \eta|_{C_W}=\widehat\varphi^*(\xi|_{C_L}),
\]
and gluing $(W,\eta)$ to $(Y\setminus\operatorname{int}N(L),\xi)$
along $\varphi$. The choice of tight extension $\eta$ is part of
the surgery data.
\end{definition}

For $r=\pm1/n$, with $n\geq1$ an integer, the resulting contact manifold is
determined up to contactomorphism by $(Y,\xi)$, $L$, and $r$
\cite[Proposition~7]{DG01}. In this case the tight extension with the
prescribed boundary data is unique up to isotopy relative to the
boundary. See Honda \cite[Proposition~4.3]{Hon00a} and the extension
to both signs of the slope in Ding--Geiges \cite[Proposition~3]{DG01}.

We recall two results of Ding--Geiges \cite{DG01,DG04},
using the explicit surgery description of
Ding--Geiges--Stipsicz \cite{DGS04} and following the
exposition in \cite{EKO23}.

\begin{lemma}[Replacement lemma, Ding--Geiges
{\cite[Proposition~9]{DG01}}]\label{lem:dg-replacement}
Let $L\subset(Y,\xi)$ be a Legendrian knot, $n\geq1$ an integer,
and $\varepsilon\in\{-1,+1\}$. Contact $\varepsilon/n$-surgery on $L$
can be replaced by contact $\varepsilon$-surgeries on $n$
Legendrian push-offs of $L$.
\end{lemma}

\begin{lemma}[Transformation lemma, Ding--Geiges
	{\cite{DG04}}]
\label{lem:dg-transformation}
Let $L\subset(Y,\xi)$ be a Legendrian knot, and fix a contact
$r$-surgery on $L$, with $r\in\mathbb Q\setminus\{0\}$ and a specified
tight extension.
\begin{enumerate}
\item If $r<0$, the contact surgery can be replaced by contact $-1$-surgeries
on a Legendrian link $L_1,\ldots,L_m$. The first component is
obtained from a push-off of $L$ by Legendrian stabilizations, and each
subsequent component from a push-off of its predecessor by further
Legendrian stabilizations. Zero stabilizations are allowed.
\item If $r>0$, choose an integer $k>1/r$. The surgery can be replaced
by contact $1/k$-surgery on $L$ and contact $r'$-surgery on a
Legendrian push-off of $L$, where
\[
 r'=\frac{r}{1-kr}<0.
\]
\end{enumerate}
\end{lemma}

Together, these lemmas replace any specified nonzero rational contact
surgery by contact $\pm1$-surgeries on a link obtained by successive
Legendrian push-offs and stabilizations. This is the only
feature of these results used in the proof of Theorem~\ref{thm:main}.

We use the following contact surgery--monodromy correspondence, due
to Gay for contact $-1$ surgery \cite{Gay02} and given for both signs
by Etnyre \cite[Theorem~5.7]{Etn06}.

\begin{proposition}[Gay \cite{Gay02}, Etnyre \cite{Etn06}]
	\label{prop:contact-surgery-monodromy}
	Let $\mathcal{O}$ be an open book on $Y$ supporting $\xi$, and
	let $L$ be a Legendrian knot in the interior of one of its pages.
	Identify this page with a surface $P$, and let $(P,\varphi)$ be the
	corresponding abstract open book. Write $\tau_L$ for the positive Dehn twist about the curve corresponding to $L$ in $P$.
	
	For $\varepsilon\in\{-1,+1\}$, the contact manifold obtained by
	contact $\varepsilon$-surgery on $L$ admits an open book supporting
	its contact structure and corresponding to the abstract open book
	\[
	(P,\varphi\circ\tau_L^{-\varepsilon}).
	\]
	In particular, the topology of the page is unchanged.
\end{proposition}

For contact $\pm1$-surgeries on a Legendrian link whose components
lie on distinct pages, apply the proposition successively.
Each surgery contributes a Dehn twist of the opposite sign,
and the topology of the page remains unchanged throughout.

\subsection{Convex Morse functions and open books}\label{sec:convex-morse}
Let $M$ be a manifold of arbitrary dimension. A smooth vector field $Z$ on $M$
is a \emph{pseudo-gradient} of a Morse function $F:M\to\mathbb R$ if there
exist a Riemannian metric on $M$ and a smooth function
$\rho:M\to(0,\infty)$ such that
\[
 dF(Z)\geq\rho\,\lVert dF\rVert^2
\]
everywhere on $M$, where the norm on covectors is induced by the
metric. Such a vector field has nondegenerate zeros
precisely at the critical points of $F$ and satisfies $dF(Z)>0$ elsewhere
\cite[Part~I, Proposition~4.2]{Gir91}.

Let $(Y,\xi)$ be a contact three-manifold.
A \emph{contact vector field} is a vector field $Z$ whose local flow
preserves $\xi$. Following Massot \cite{Mas12}, a pair $(F,Z)$,
where $F$ is a Morse function on $Y$ and $Z$ is a contact vector
field that is a pseudo-gradient of $F$, is called a
\emph{$\xi$-convex Morse function}. It is \emph{ordered} if
$F(u)<F(v)$ for any critical points $u,v$
such that the index of $u$ is less than the index of $v$.

For such a pair, the \emph{characteristic surface} of $Z$ is
\[
 C_Z=\{y\in Y:Z_y\in\xi_y\}.
\]
It is a smooth surface invariant under the flow of $Z$
\cite[Part~I, Proposition~2.5 and Exemple~2.6]{Gir91}.

The following construction is due to Giroux; see
\cite[Part~III]{Gir91} for the contact handle description.
We use the formulation in \cite[Proposition~1]{Mas12}.

\begin{proposition}[Giroux \cite{Gir91}]\label{prop:giroux-convex-open-book}
Let $(Y,\xi)$ be a closed cooriented contact three-manifold and let
$(F,Z)$ be an ordered $\xi$-convex Morse function. Choose a regular
value $a$ above all critical values of indices zero and one, and below
all critical values of indices two and three. Then
\[
 B=C_Z\cap F^{-1}(a)
\]
is the binding of an open book whose pages include the closures of
$C_Z\cap\{F>a\}$ and $C_Z\cap\{F<a\}$. After a possible perturbation
of the open book supported in an arbitrarily small neighborhood of
the binding, it supports $\xi$.
\end{proposition}

\subsection{Contact structures on Seifert fibered manifolds}
\label{sec:seifert-contact}
A \emph{Seifert fibration} is a decomposition of a three-manifold $Y$
into circles, called \emph{fibers}. Each fiber has a solid torus
neighborhood with the following local model: start with
$D^2\times S^1$, decomposed into the circles $\{z\}\times S^1$,
and take the quotient by a finite cyclic group acting by rotations
on each factor and freely on the product.

A fiber is \emph{regular} if it has a neighborhood diffeomorphic
to $D^2\times S^1$ with the fibers corresponding to the circles
$\{z\}\times S^1$. Otherwise, it is \emph{exceptional}.
Collapsing each fiber to a point gives a surface $\Sigma$, called
the \emph{base surface}, and a quotient map $p:Y\to\Sigma$.
The images of the exceptional fibers are distinguished points
of $\Sigma$.

We now consider a Seifert fibration $p:Y\to\Sigma_g$, where $Y$
is closed and $\Sigma_g$ is a closed oriented surface of genus
$g\geq1$. Let $\xi$ be a contact structure on $Y$, and choose
a regular fiber $K$. A product neighborhood of $K$
compatible with $p$ determines its \emph{fiber framing}. For a Legendrian knot
$L\subset(Y,\xi)$ and a smooth isotopy $\psi$ taking $K$ to $L$,
let $t(L,\psi)$ be the twisting of the contact framing of $L$
relative to the transported fiber framing. Following Massot
\cite[Introduction]{Mas08}, we use the full \emph{maximal twisting number}
\[
 t(\xi)=\sup_{L,\psi}t(L,\psi),
\]
where $L$ ranges over Legendrian knots smoothly isotopic to $K$
and $\psi$ ranges over smooth isotopies taking $K$ to $L$.
We do not truncate this supremum at zero.

To state the normal form we use below, let $s$ be the number of
exceptional fibers of $p$. Orient the fibers so that the base
orientation followed by the fiber orientation agrees with that of $Y$.
Choose disjoint disks $D_0,D_1,\ldots,D_s$ in the base: $D_0$ contains
no exceptional point, and each $D_i$, $i\geq1$, contains exactly one,
accounting for all exceptional fibers. Set
\[
 R=\Sigma_g\setminus\bigcup_{i=0}^s\operatorname{int}(D_i),
 \qquad S^1=\mathbb R/2\pi\mathbb Z.
\]
Write $\vartheta$ for the circle coordinate on $S^1$.

\begin{proposition}[Massot's normal form, twisting-$-1$ case
	{\cite[Section~5.2 and Proposition~5.5]{Mas08}}]
	\label{prop:massot-normal-form}
	Let $p:Y\to\Sigma_g$ be a Seifert fibration of a closed oriented
	three-manifold over a closed oriented surface of genus $g\geq1$.
	Let $\xi$ be a positive cooriented contact structure on $Y$
	with maximal twisting number $t(\xi)=-1$ relative to $p$.
	Choose the disks $D_0,\ldots,D_s$ and the surface $R$ as above.
	
	Then there exist a contact structure $\xi'$ on $Y$ isotopic to $\xi$,
	an orientation-preserving, fiber-preserving diffeomorphism
	\[
	\Psi:R\times S^1\longrightarrow p^{-1}(R)
	\]
	covering the identity on $R$, a nowhere-zero one-form $\lambda$
	on $R$, and a complex structure $J$ on $R$ inducing the orientation
	of the base, such that
	\[
	\Psi^*\bigl(\xi'|_{p^{-1}(R)}\bigr)
	=
	\ker\bigl(\cos\vartheta\,\lambda
	+\sin\vartheta\,\lambda\circ J\bigr).
	\]
	Here the one-forms on the right are pulled back from $R$ by
	the projection $R\times S^1\to R$, and
	$(\lambda\circ J)(v)=\lambda(Jv)$.
	The displayed form induces the coorientation of the pulled-back
	contact structure, and the equality holds on all of $R\times S^1$,
	including its boundary.
\end{proposition}

For later use, we retain the restrictions
$\xi'|_{p^{-1}(D_i)}$ to the removed solid tori, together with
their original gluing maps. These restrictions are tight.
Indeed, overtwisted contact structures have infinite maximal
twisting number \cite[Lemma~4.7]{Mas08}, so $\xi$ is tight.
Its isotopic representative $\xi'$ and the restrictions of
$\xi'$ to these solid tori are therefore tight as well.

\section{Two constructions used in the proof}\label{sec:constructions}

In this section, we recall two constructions used in the proof of
Theorem~\ref{thm:main}. First, we describe Massot's construction of a genus-one open book
supporting the canonical contact structure on the bundle of
cooriented lines of a closed oriented surface of positive genus.
We revisit his argument to highlight a detail needed later:
one Legendrian fiber lies in the interior of a page of this open book.

Second, starting from a Legendrian knot in the interior of a page of
an open book supporting a given contact structure, we consider links
obtained by iterated Legendrian push-offs and stabilizations, where
each operation may be applied to any component already constructed.
Following the arguments of Onaran and Ozbagci, we explain how to place their components on pairwise distinct pages
of an open book supporting the same contact structure, obtained by
positive stabilizations that preserve the genus of the pages.

\subsection{A genus-one open book}
\label{sec:cotangent}\label{sec:source}
In \cite[Section~2]{Mas12}, Massot
obtains a genus-one open book supporting the canonical contact structure on the
bundle of cooriented lines of a closed oriented surface of genus
$g\geq1$. His argument begins by adapting Giroux's construction of a convex
Morse function on the bundle of non-cooriented hyperplanes,
starting from a Morse function on the base
\cite[Part~I, Exemple~4.8]{Gir91}.
He then shows that, in his setting, we can choose a Morse function on the base so that
the resulting open book has genus one. We use the configuration of
curves described by Dehornoy--Ozbagci \cite{DO24} to choose our
Morse function. The resulting open book has fewer binding components,
which makes the page easier to draw in Section~\ref{sec:genus-two-example}.

Fix $g\geq1$. The \emph{bundle of
cooriented lines} of $\Sigma_g$ is the circle bundle $\pi:V\to\Sigma_g$ whose fiber
over $x$ consists of the one-dimensional vector subspaces
$\ell\subset T_x\Sigma_g$, each equipped with a coorientation, that
is, an orientation of $T_x\Sigma_g/\ell$.
The \emph{canonical contact structure} on $V$ is
\[
 (\xiCan)_{(x,\ell)}=(d\pi_{(x,\ell)})^{-1}(\ell),
\]
with the coorientation induced by that of $\ell$. Every fiber of
$\pi$ is Legendrian, since its tangent vectors lie in $\ker d\pi$.

A diffeomorphism $\psi$ of the base naturally lifts to
a bundle diffeomorphism $(x,\ell)\mapsto(\psi(x),d\psi_x(\ell))$. This lift preserves $\xiCan$. The flow of a vector
field $X$ therefore naturally lifts to a contact flow on $V$; we denote its
infinitesimal generator by $\widehat X$. The other preliminaries for this section can be found in Section~\ref{sec:convex-morse}.

\begin{proposition}[Massot \cite{Mas12}]
\label{prop:cotangent-open-book}
Let $\pi:V\to\Sigma_g$ be the bundle of cooriented lines of a closed
oriented surface of genus $g\geq1$, with its canonical contact
structure $\xiCan$. Then $V$ admits a genus-one open book supporting
$\xiCan$ that contains a Legendrian fiber $\pi^{-1}(q)$ in the
interior of one of its pages, for some $q\in\Sigma_g$.
\end{proposition}

\begin{proof}[Sketch of the Proof]
In Step~1, we recall Massot's adaptation of Giroux's construction
of a convex Morse function. In Step~2, we use Massot's argument
to obtain an open book supporting the canonical contact structure and observe that one of its pages
contains a Legendrian fiber. In Step~3, we choose the Morse function
on the base following Dehornoy--Ozbagci and show that the resulting
open book has genus one.
	
\emph{Step 1. The general construction.} Let $f:\Sigma_g\to\mathbb R$ be a Morse function and choose a
pseudo-gradient $X$ of $f$ whose linearization has
real, distinct eigenvalues at each critical point, using the local
choices of \cite[Section~2.1]{Mas12}.
Since $d\pi(\widehat X)=X\circ\pi$, the lift $\widehat X$ is
vertical precisely over the critical points of $f$.
For each such point $p$, write $V_p=\pi^{-1}(p)$.
The condition on the eigenvalues implies that
$\widehat X|_{V_p}$ is a pseudo-gradient of a Morse function
$g_p:V_p\to\mathbb R$ with four critical points, corresponding
to the two eigendirections of $d_pX$, each with its two possible
coorientations.

Using local trivializations, extend the functions $g_p$
constantly in the base direction to neighborhoods of their
respective fibers. Choose cutoff
functions $\chi_p$ with disjoint supports in these neighborhoods,
equal to one near $V_p$, and set
\[
F=f\circ\pi+
\varepsilon\sum_{p\in\operatorname{Crit}(f)}\chi_p g_p.
\]
For sufficiently small $\varepsilon>0$, $F$ is a Morse function and
$\widehat X$ is a pseudo-gradient of $F$, as Massot verifies in
\cite[Section~2.1]{Mas12}. Since the flow of $\widehat X$ preserves
$\xiCan$, the pair $(F,\widehat X)$ is a $\xiCan$-convex Morse function.

\smallskip\noindent\emph{Step 2. An open book with a page containing a fiber.}
If we take $f$ with critical values $-1$, $0$ and $1$ at its
minima, saddles and maxima, respectively, and choose each $g_p$
to have value $-1$ at its minima and $1$ at its maxima, then,
for sufficiently small $\varepsilon>0$, it is shown in \cite[Section~2.2]{Mas12} that the pair
$(F,\widehat X)$ is an ordered $\xiCan$-convex Morse function,
with zero separating the critical values of indices one and two.\footnote{Massot uses critical values
	$0,1,2$ on the base and takes $1$ as the separating regular
	value on the total space. Our normalization places the
	separating regular value at $0$.}

Since $\widehat X$ projects to $X$, its characteristic surface is
\[
 C=C_{\widehat X}=\{(x,\ell)\in V:X_x\in\ell\}.
\]
Proposition~\ref{prop:giroux-convex-open-book} gives an open
book with binding $B=C\cap F^{-1}(0)$ and a page
$P=\overline{C\cap\{F<0\}}$. Since $\Sigma_g$ is closed, $f$ has a minimum; choose one and call it
$q$. The equality $X_q=0$ puts the whole Legendrian fiber
$K=\pi^{-1}(q)$ in $C$. We take $\varepsilon$ small enough that
$F<0$ on $K$, so $K$ lies in the interior of $P$.

By Proposition~\ref{prop:giroux-convex-open-book}, to make this open book support $\xiCan$ we might need to allow a perturbation of this open book near the binding. Since $K$ lies in the
interior of $P$, this adjustment can be supported away from $K$.
The resulting open book supports $\xiCan$ and has a page agreeing
with $P$ near the same Legendrian fiber $K$.

\smallskip\noindent\emph{Step 3. Choose the Morse function and compute the genus.}
To choose the Morse function, we use the following configuration
from Dehornoy--Ozbagci \cite{DO24}. Consider a collection of $2g$
simple closed curves on $\Sigma_g$
whose union $\Gamma$ is connected, has exactly $2g$ transverse
double points and no other intersections, and cuts the surface
into two open disks. We also require that each arc between
crossings have a different complementary disk on either side.

Set $f=0$ on $\Gamma$, taking $f$ negative in one complementary disk
and positive in the other. Near each crossing, use the saddle model
$f(u,v)=uv$, and along the remaining arcs use a signed transverse
coordinate. Extend over the two disks with a single minimum $q$ of
value $-1$ in the negative disk and a single maximum of value $1$
in the positive disk, with no other critical points. Thus $f$ has
one minimum, $2g$ saddles of value zero, and one maximum.

At the saddles, choose $X$ and the fiber functions $g_p$ as in
Massot's local model \cite[Section~2.2]{Mas12}. His calculation
gives two binding components for each of the $2g$ curves and a
contribution of $-2$ to $\chi(P)$ for each of the $2g$ saddles.
Thus $P$ has $4g$ boundary components and $\chi(P)=-4g$, so
\[
2-2g(P)-4g=-4g,
\]
and $P$ has genus one. The adjustment near the binding preserves
this genus.
\end{proof}

\subsection{An example over a genus-two surface}\label{sec:genus-two-example}

\begin{figure}[htbp]
  \centering
  \includegraphics[width=.42\linewidth]{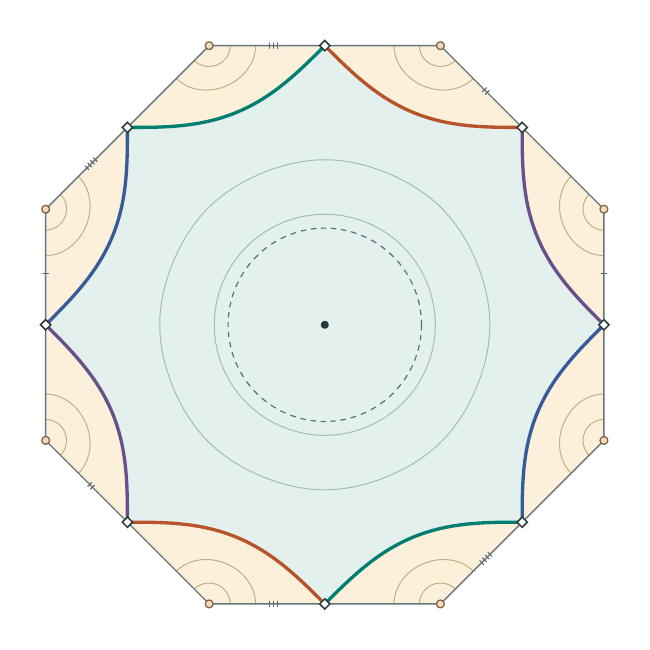}
  \caption{Level curves of $f$ on $\Sigma_2$. The colored curves
    form the zero level. The dashed circle bounds the disk around
    $q$ drawn separately in Figure~\ref{fig:genus-two-page}.}
  \label{fig:genus-two-morse}
\end{figure}

Figure~\ref{fig:genus-two-morse} shows a choice of Morse function
for Step~3 when $g=2$. We draw $\Sigma_2$ as a regular octagon with
opposite sides identified by translation. The center is the minimum
$q$, the side midpoints give four saddles, and the eight vertices
represent a single point, the maximum.

Here is an explicit description of the level curves. The quotient of
$\Sigma_2$ by the half-turn about the center of the octagon is a
sphere. Write $z$ for the quotient map in a complex coordinate on
the sphere chosen so that the minimum lies over $0$, the maximum
over $\infty$, and the four saddles over $1,i,-1,-i$. The function
drawn in the figure is
\[
 f=\frac{|z|-1}{|z|+1},
\]
with $f=1$ over $\infty$. The function is smooth at the minimum
because there is a local coordinate $w$ with $z=w^2$ there. Using
$1/z$ gives the same conclusion at the maximum. The zero level is
the union of four simple closed curves meeting at the four saddles.
For $-1<s<0$, the level $f^{-1}(s)$ is a circle around $q$. For
$0<s<1$, it appears as arcs near the corners of the octagon.
Identifying opposite sides joins these arcs into one circle around
the maximum.

\begin{figure}[htbp]
  \centering
  \includegraphics[width=.83\linewidth]{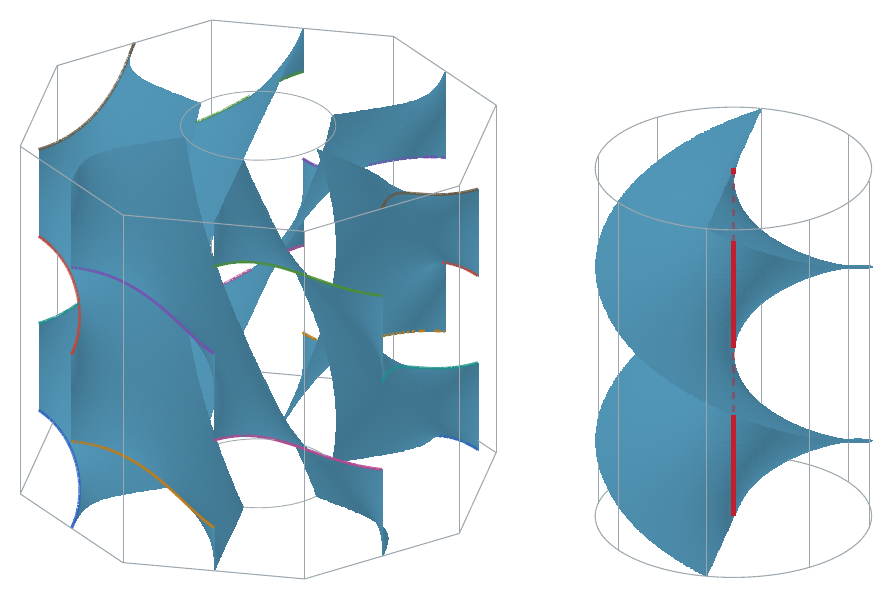}
  \caption{A page of the open book supporting $\xiCan$ on $V$.
    The two pieces of the blue surface join under the identifications
    described above. In the solid torus on the right, the endpoints
    of the red segment are identified to give the Legendrian fiber $K$.}
  \label{fig:genus-two-page}
\end{figure}

To draw the bundle of cooriented lines $\pi:V\to\Sigma_2$, we cut
out a small disk around $q$ and draw it enlarged on the right in
Figure~\ref{fig:genus-two-page}. Above a fixed point $x$, moving
from bottom to top runs once through the cooriented lines in
$T_x\Sigma_2$. In each piece we identify the top and bottom, and in
the octagon we identify opposite sides at the same height.
Write $t$ for the height over the punctured octagon and $\tau$ for
the height over the disk, both measured in turns. If $\sigma$ runs
counterclockwise around the rim of the disk, also in turns, the two
pieces are glued at the rim by
\[
 t=\tau-2\sigma\pmod{1}.
\]
Thus one trip around the rim at constant height on the right makes
two turns downward in the fiber coordinate on the left.

The blue surface is the page $P$ described in Step~2. Its eight
boundary components form the binding, and the four saddles give
$\chi(P)=-8$, so $P$ has genus one. The red segment over $q$
represents the entire circle $K=\pi^{-1}(q)$. To see why it lies
in the interior of $P$, recall that $X_q=0$. Every cooriented line
over $q$ therefore belongs to the characteristic surface $C$, and
$F$ is negative along all of $K$. Its tangent vectors project
to zero under $d\pi$, so $K$ is Legendrian for $\xiCan$.

In the \companionlink{interactive animations}, you can follow the level
curves through the saddles and rotate the view to see the Legendrian
fiber inside the page.

\subsection{Legendrian links on pages of open books}
\label{sec:rational}\label{sec:placement}
Ozbagci \cite[Theorem~11]{Ozb06} gives an algorithm for constructing
an open book supporting a contact structure obtained by rational
contact surgery on a Legendrian link in the standard contact $S^3$.
Onaran \cite[Theorem~5.10]{Ona10} shows that if a Legendrian
knot lies in the interior of a page of a planar open book supporting
a given contact structure, then any specified nonzero rational contact
surgery on it produces a contact structure supported by a planar open
book. Both arguments use Etnyre's observation \cite{Etn04} that either
stabilization of a Legendrian knot on a page of an open book supporting
the given contact structure can be realized on a page of a trivial
positive stabilization of that open book. See also Onaran
\cite[Lemma~2.1(1) and Figure~2]{Ona10}. Here a
\emph{trivial positive stabilization} is the open book obtained from
the original one by plumbing a positive Hopf band along a
boundary-parallel properly embedded arc in one of its pages.

The following proposition isolates a construction
underlying their proofs.

\begin{proposition}[Ozbagci \cite{Ozb06}, Onaran \cite{Ona10}]
\label{lem:rational-placement}
Let $\mathcal{O}$ be a genus-$h$ open book on a closed oriented
three-manifold $Y$, and suppose that it supports a contact structure
$\xi$. Let $L$ be a Legendrian knot in the interior of one of its pages.
Consider a Legendrian link obtained from $L$
by iterated Legendrian push-offs and stabilizations, where at each stage
either operation may be applied to any component already constructed.
Then the components of this link are contained on pairwise distinct
pages of a genus-$h$ open book $\mathcal{O}'$ on $Y$ supporting $\xi$,
obtained up to isotopy from $\mathcal{O}$ by finitely many trivial positive
stabilizations.
\end{proposition}

\begin{proof}[Sketch of the Proof]
Starting with $L$ on the given page of $\mathcal{O}$, we follow the sequence of
push-offs and stabilizations that produces the given link. We prove by
induction that the components present at each stage lie on pairwise
distinct pages of a genus-$h$ open book supporting $\xi$.

The initial case is the hypothesis that $L$ lies in the interior of a
page of $\mathcal{O}$. Suppose now that a
link $L'$ has been constructed and its components lie on pairwise
distinct pages of a genus-$h$ open book supporting $\xi$, obtained
up to isotopy from $\mathcal{O}$ by trivial positive stabilizations. Let $K$ be
the component of $L'$ to which the next operation is applied.

If the next operation is a push-off, work in a sufficiently small
standard Legendrian neighborhood of $K$, disjoint from the other
components of $L'$. Choose a contact form for $\xi$ satisfying the
support conditions for the current open book. After a local isotopy of
the open book near $K$, the nearby pages are locally obtained from the
page containing $K$ by the Reeb flow of this contact form.
A small nonzero translate of $K$ by the flow of the Reeb vector field
is therefore a Legendrian push-off. Choose the translation time so that
the new component lies on a page different from those already
used.\footnote{In \cite[Section~3]{Ozb06}, the final surgery link
  is described as lying on a single page, while in the proof of
  \cite[Theorem~5.10]{Ona10}, several Legendrian push-offs are described
  as lying on the same page. We may be overlooking an implicit
  convention here, but such a placement cannot use parallel curves
  cobounding an annulus in the interior of the page. Indeed, the
  exterior derivative of a compatible contact form is positive there,
  so these curves cannot both be Legendrian, by Stokes' theorem. We
  therefore realize the push-offs on distinct nearby pages.}

If the next operation is a stabilization of $K$, use a trivial positive
stabilization of the current open book and the local move of
\cite[Lemma~2.1(1) and Figure~2]{Ona10}. This realizes the prescribed
stabilization of $K$ on the enlarged page corresponding to the page
that contained $K$. Since the stabilization is trivial, the genus of
the open book stays $h$; see also
\cite[Section~5]{Ona10}.
Since the other components of $L'$ lie in the interiors of different
pages, we can perform the local construction away from them. The new
open book supporting $\xi$ therefore agrees with the previous one near
these components. After replacing $K$ by its stabilization, all
components again lie in the interiors of pairwise distinct pages.

In either case, the resulting link satisfies the inductive assertion,
proving what we wanted.
\end{proof}

\section{Proof of the main theorem}\label{sec:main-proof}

Let $p:Y\to\Sigma_g$ and $\xi$ satisfy the hypotheses of
Theorem~\ref{thm:main}, and let $\pi:V\to\Sigma_g$ be the bundle of
cooriented lines with its canonical contact structure $\xiCan$.
Proposition~\ref{prop:cotangent-open-book} gives a genus-one open book
on $V$ supporting $\xiCan$ with a Legendrian fiber on one of its pages.
To exploit this construction, we first identify the complement of a solid
torus in $Y$ with the exterior of a Legendrian fiber in $V$. We then
determine what happens when we glue the solid torus back.

\subsection{Identifying the exterior}
Choose the isotopic representative $\xi'$ and the trivialization
$\Psi:R\times S^1\to p^{-1}(R)$ given by Massot's normal form
(Proposition~\ref{prop:massot-normal-form}). By Gray's stability
theorem, a genus-one open book on $Y$ supporting $\xi'$ gives one
supporting $\xi$.

\begin{lemma}[Identification of the exterior]\label{lem:cotangent-exterior}
There is a disk $D\subset\Sigma_g$, which contains the exceptional point if such a point exists, such that $U=p^{-1}(D)$ is a solid torus and
$\xi'|_U$ is tight. The solid torus $\pi^{-1}(D)$ is a standard
Legendrian neighborhood $N(K)$ of a fiber $K$ of $\pi$, and there
is a contactomorphism
\[
 (Y\setminus\operatorname{int}U,\xi')
 \cong
 (V\setminus\operatorname{int}N(K),\xiCan).
\]
This contactomorphism extends over a collar of $\partial U$ inside $U$,
taking it to a collar of $\partial N(K)$ inside $N(K)$.
\end{lemma}

\begin{proof}
If there is one exceptional fiber, join the disks $D_0$ and $D_1$
of Section~\ref{sec:seifert-contact} by an embedded arc in $R$ and
take a disk neighborhood $D$ of their union with the arc.
If there are no exceptional fibers, take a slightly larger disk $D$
around $D_0$. In either case the complement of $\operatorname{int}D$
and a two-sided collar of $\partial D$ lie in $R$. Since $D$
contains at most one exceptional point, $U=p^{-1}(D)$ is a solid
torus. As observed in Section~\ref{sec:seifert-contact}, $\xi'$ is
tight, so its restriction to $U$ is tight as well.

We spell out the degree-one case of the fiberwise covering in
Massot's proof of Proposition~5.5 \cite{Mas08}.
Let $\lambda$ and $J$ be as in Proposition~\ref{prop:massot-normal-form}.
For each $x\in R$, the covectors $\lambda_x$ and $\lambda_x\circ J_x$
form a basis of $T_x^*R$. Thus every positive ray in $T_x^*R$
contains exactly one covector of the form
\[
\beta_{x,\vartheta}
=\cos\vartheta\,\lambda_x+\sin\vartheta\,\lambda_x\circ J_x,
\qquad \vartheta\in S^1.
\]
It follows that each cooriented line in $T_xR$ occurs exactly once
as the kernel of $\beta_{x,\vartheta}$, with the coorientation
induced by this covector. This gives a
fiber-preserving diffeomorphism
\[
 \Phi:R\times S^1\longrightarrow\pi^{-1}(R),\qquad
 (x,\vartheta)\longmapsto (x,\ker\beta_{x,\vartheta}).
\]
By the definition of $\xiCan$, a vector belongs to $\Phi^*\xiCan$
exactly when its projection to $T_xR$ lies in $\ker\beta_{x,\vartheta}$.
This is precisely the plane $\Psi^*\xi'$ in Massot's normal form,
with the same coorientation. Thus $\Phi\circ\Psi^{-1}$ identifies
the exteriors of $p^{-1}(D)$ and $\pi^{-1}(D)$ and extends across
their boundaries, since the collar of $\partial D$ lies in $R$.

To identify $\pi^{-1}(D)$, choose oriented coordinates $(x,y)$ on
an open neighborhood of $D$ in $\Sigma_g$ such that $D$ is given
by $x^2+y^2\leq\delta^2$ for some $\delta>0$. Let $q\in D$ be
the point with coordinates $(0,0)$. Over this neighborhood, use
the fiber coordinate $\vartheta$ for which a cooriented line at
$(x,y)$ is the kernel of $\cos\vartheta\,dx-\sin\vartheta\,dy$,
with the coorientation induced by this covector. By the definition
of $\xiCan$, the same expression defines the canonical contact
structure in the coordinates $(x,y,\vartheta)$.

Now set
\[
z=x\cos\vartheta-y\sin\vartheta,\qquad
u=-x\sin\vartheta-y\cos\vartheta.
\]
Then $dz-u\,d\vartheta=\cos\vartheta\,dx-\sin\vartheta\,dy$ and
$u^2+z^2=x^2+y^2$. Thus, in the coordinates $(\vartheta,u,z)$,
$\pi^{-1}(D)$ is the standard Legendrian neighborhood
$\{u^2+z^2\leq\delta^2\}$ of Section~\ref{sec:contact-surgery},
with core $K=\pi^{-1}(q)=\{u=z=0\}$.
\end{proof}

\subsection{Identifying the contact surgery}
\begin{lemma}[Identification of the contact surgery]\label{lem:cotangent-surgery}
Let $U$ and $K$ be as in Lemma~\ref{lem:cotangent-exterior}, and let
\[
 F:(Y\setminus\operatorname{int}U,\xi')
 \longrightarrow (V\setminus\operatorname{int}N(K),\xiCan)
\]
be the contactomorphism constructed there. Write
$\varphi=F|_{\partial U}:\partial U\to\partial N(K)$ for its
boundary restriction. Then $(Y,\xi')$ is
contactomorphic either to $(V,\xiCan)$ or to the result of contact
$r$-surgery on $K$ for some $r\in\mathbb Q\setminus\{0\}$. In the
surgery case, the attaching map is $\varphi$ and the chosen tight
extension is $\xi'|_U$.
\end{lemma}

\begin{proof}
By Lemma~\ref{lem:cotangent-exterior}, gluing the tight solid torus
$(U,\xi'|_U)$ to the exterior of $K$ along $\varphi$ recovers
$(Y,\xi')$, and the contact structures agree on the boundary collars.
Write $a\mu+b\lambda_K$ for the image of the meridian of $U$ under
$\varphi$. Tightness rules out $a=0$, since the contact longitude
would then bound a meridional disk in $U$ with twisting zero, as
observed in part~(1) of the remark following the surgery construction
in \cite[Section~3]{DG01}. If $b=0$, the meridians agree up to sign,
so uniqueness of the tight extension with this boundary condition
\cite[Proposition~3]{DG01} gives $(Y,\xi')\cong(V,\xiCan)$.
Otherwise, Definition~\ref{def:contact-surgery} identifies the gluing
as contact $a/b$-surgery on $K$, with $a/b\neq0$ and tight extension
$\xi'|_U$.
\end{proof}

\subsection{Piecing everything together}\label{sec:conclusion-main-proof}
\begin{proof}[Proof of Theorem~\ref{thm:main}]
Choose a genus-one open book $\mathcal{O}$ on $V$ supporting
$\xiCan$ as in Proposition~\ref{prop:cotangent-open-book}. Since
diffeomorphisms of the base lift to contactomorphisms of $V$, we may
choose $\mathcal{O}$ so that the fiber $K$ of
Lemma~\ref{lem:cotangent-exterior} lies in the interior of one of its pages.
If $(Y,\xi')$ is contactomorphic to $(V,\xiCan)$, transporting
$\mathcal{O}$ gives the desired open book. Otherwise,
Lemma~\ref{lem:cotangent-surgery} expresses $(Y,\xi')$ as the result
of a nonzero rational contact surgery on $K$.

The Ding--Geiges replacement and transformation lemmas
(Lemmas~\ref{lem:dg-replacement} and~\ref{lem:dg-transformation})
replace this contact surgery by contact $\pm1$-surgeries on a Legendrian link obtained from $K$ by
successive Legendrian push-offs and stabilizations.
Proposition~\ref{lem:rational-placement} places the components of this Legendrian link on
pairwise distinct pages of an open book $\mathcal{O}'$ still supporting
$\xiCan$. It is obtained from $\mathcal{O}$ up to isotopy by trivial positive
stabilizations, so its pages still have genus one.

Applying Proposition~\ref{prop:contact-surgery-monodromy} successively
to the components of this Legendrian link gives a genus-one open book on $Y$ supporting $\xi'$.
By Gray's stability theorem, $\xi$ also admits such an open book.
Thus $\sg(\xi)\leq1$.
\end{proof}

\section{Proofs of the corollaries}\label{sec:applications}

We use Massot's conventions for the normalized Seifert invariants
and the rational Euler number \cite[Section~1.3]{Mas08}. If a Seifert
fibration $p:Y\to\Sigma_g$ has normalized invariants
$(g,b;(\alpha_1,\beta_1),\ldots,(\alpha_s,\beta_s))$, where $b$ is
the integer term and $(\alpha_i,\beta_i)$ is the pair associated
with the $i$th exceptional fiber, then its rational Euler number is
\[
e=-b-\sum_{i=1}^s\frac{\beta_i}{\alpha_i}.
\]
For a circle bundle this reduces to the ordinary Euler number $e=-b$.

The proofs of Corollaries~\ref{cor:boundary} and~\ref{cor:bw} use the
following observation.

\begin{lemma}\label{lem:transverse-twisting}
Let $p:Y\to\Sigma_g$ be a Seifert fibration of a closed oriented
three-manifold over a closed oriented surface of genus $g\geq1$, and
suppose that its rational Euler number is negative. If a positive
cooriented contact structure $\xi$ on $Y$ is isotopic to one
transverse to the fibers of $p$, then its maximal twisting number
relative to $p$ is $t(\xi)=-1$.
\end{lemma}

\begin{proof}
Transversality gives $t(\xi)<0$ \cite[Proposition~4.5]{Mas08}.
Suppose that $t(\xi)=-m$ with $m>1$. As in the case $m=1$ recalled in
Section~\ref{sec:seifert-contact}, Massot's normal form uses a
nowhere-zero one-form $\lambda$ on the surface $R$ obtained by
removing the interiors of the disks $D_0,\ldots,D_s$ from $\Sigma_g$.
Extend $\lambda$ over these disks with isolated zeros. The total
index of its zeros in $D_i$ is the index of $\lambda$ around
$\partial D_i$. By \cite[Theorem~E]{Mas08}, this index is $mb$ for
$D_0$ and $\lceil m\beta_i/\alpha_i\rceil$ for $D_i$, $1\leq i\leq s$.
Since $\lambda$ has no zeros on $R$, the Poincar\'e--Hopf theorem
on $\Sigma_g$ gives
\[
2-2g
= mb+\sum_{i=1}^s\left\lceil\frac{m\beta_i}{\alpha_i}\right\rceil
\geq -me > 0,
\]
as in \cite[Section~5.3]{Mas08}. This contradicts $g\geq1$.
Hence $t(\xi)=-1$.
\end{proof}

\subsection{Powers of a boundary twist}\label{sec:boundary-application}
\begin{proof}[Proof of Corollary~\ref{cor:boundary}]
Ozbagci's construction \cite{Ozb07} realizes the abstract open book
$(P_{g,1},\tau_\partial^n)$, for $g,n\geq1$, on a Seifert
fibered manifold over $\Sigma_g$. Identify $P_{g,1}$ with
$\Sigma_g\setminus\operatorname{int}D$ for a disk $D$ in the base.
On the boundary of $P_{g,1}\times S^1$, write $c$ for a copy of
$\partial D$ oriented as the boundary of $D$, and $f$ for a
positively oriented circle fiber. The construction attaches a
solid torus whose meridian represents $n[c]+[f]$ on the boundary
of the product and gives a representative of
$\xi_{g,n}$ positively transverse to the fibers.

For $n=1$ the gluing gives a circle bundle with integer term $b=1$.
For $n>1$ it gives one exceptional fiber with pair $(n,1)$ and
integer term $b=0$. Thus the rational Euler number is $e=-1/n$ in
both cases. Lemma~\ref{lem:transverse-twisting} gives $t(\xi_{g,n})=-1$, so
Theorem~\ref{thm:main} gives $\sg(\xi_{g,n})\leq1$.

For the lower bound, write $\tau_\partial^n$ as a product of $n$
positive boundary twists. The curve of any one of these twists
bounds a genus-$g$ subsurface with one boundary component.
Wand's obstruction \cite[Corollary~7.6]{Wan12} therefore rules out
a planar open book supporting $\xi_{g,n}$. Hence
$\sg(\xi_{g,n})=1$.
\end{proof}

\begin{remark}\label{rem:identity-monodromy}
For $n=0$ there is a planar open book supporting $\xi_{g,0}$.
Indeed, the abstract open books $(P_{g,1},\mathrm{id})$ and
$(P_{0,2g+1},\mathrm{id})$ are both obtained from
$(D^2,\mathrm{id})$ by attaching $2g$ one-handles to the page
and extending the monodromy by the identity. Each attachment takes
the contact connected sum with the standard tight contact structure
on $S^1\times S^2$ \cite[proof of Lemma~5.14]{Etn06}. The two open books
therefore support contactomorphic contact structures, and the
second has planar pages.
\end{remark}

\subsection{Boothby--Wang contact structures}\label{sec:bw-application}
\begin{proof}[Proof of Corollary~\ref{cor:bw}]
Let $p:Y\to\Sigma_g$ be the circle bundle of Euler number $-d$,
where $g,d\geq1$, and let $\xi$ be its Boothby--Wang contact
structure. Etg\"u and Ozbagci \cite{EtO06} realize the abstract open book
$(P_{g,d},\tau_{\delta_1}\cdots\tau_{\delta_d})$ on $Y$, with
$d$ distinct fibers of $p$ as its binding. This open book supports
$\xi$ \cite[Section~1]{GGP20}. For $d=1$ this is precisely the open
book of Corollary~\ref{cor:boundary} with $n=1$.

The connection form defining $\xi$ is positive on the
oriented fibers, so $\xi$ is transverse to them. Since $-d<0$,
Lemma~\ref{lem:transverse-twisting} gives $t(\xi)=-1$.
There are no exceptional fibers, so Theorem~\ref{thm:main} gives
$\sg(\xi)\leq1$. Ghiggini--Golla--Plamenevskaya
\cite[Corollary~1.8]{GGP20} prove that this contact structure
is nonplanar for $g\geq1$. Thus $\sg(\xi)=1$.
\end{proof}

\enlargethispage{2\baselineskip}
\bibliographystyle{alpha}
\bibliography{references}
\enlargethispage{3\baselineskip}
\end{document}